\documentclass[11pt,reqno]{amsart}
\usepackage[T1]{fontenc}
\usepackage{amsmath,amssymb,amsthm}
\allowdisplaybreaks
 \usepackage{lmodern}
\usepackage[margin=1.15in]{geometry}

\newtheorem{theorem}{Theorem}[section]
\newtheorem{lemma}[theorem]{Lemma}
\newtheorem{corollary}[theorem]{Corollary}
\newtheorem{conjecture}{Conjecture}
\theoremstyle{definition}

\title[Ranges of Reverse Derivations]
{Ranges of Reverse Derivations on Banach Algebras}
\author[Shan Li]{Shan Li }
\address{School of Mathematics and Physics, Jiangsu University of Technology, Changzhou,
Jiangsu 213001, P.R. China}
\email{lishan\_math@163.com}
\author{Jiankui Li\textsuperscript{*}}
\address{School of Mathematics, East China University of Science and Technology, Shanghai
200237, P.R. China}
\email{jkli@ecust.edu.cn}

\thanks{\textsuperscript{*}Corresponding author.}
\date{}

\subjclass[2020]{47B47,46H05,16W25}

\keywords{Banach algebra, reverse derivation, Jacobson radical}

\begin{document}
\maketitle
\begin{abstract}
We prove that each linear reverse derivation from a Banach algebra $A$ into itself
has its range in its Jacobson radical. This gives affirmative answers to Conjectures 1 and 2 of Hosseini \cite{Hosseini} and shows that the additional commutator conditions in both conjectures are unnecessary.
\end{abstract} 

\section{Introduction}

Let $A$ be a Banach algebra over
$\mathbb C$. A linear map
$d:A\to A$ is called a \emph{derivation} if
$d(ab)=d(a)b+ad(b)$ for each  $a,b\in A$; and a \emph{reverse derivation} if
\begin{align*}
\delta(ab)=\delta(b)a+b\delta(a)
\end{align*}
for each  $a,b\in A$.
On the commutative algebra, the notions of derivation and reverse derivation coincide. In the noncommutative setting, however, the two notions are generally distinct. This distinction naturally motivates a comparison of the ranges of derivations and reverse derivations.

The study of the ranges of derivations has a long and distinguished history in the theory of Banach algebras.
In 1955, Singer and Wermer \cite{SW} proved that each bounded derivation on a commutative  Banach algebra maps the algebra into its Jacobson radical. 
In 1988, Thomas \cite{Thomas} showed  that  Singer and Wermer's  result holds even if the derivation is unbounded.
Together, these results reveal a close connection between the ranges of derivations and the radical structure of commutative Banach algebras. However, this radical range fails in general for noncommutative Banach algebras.
Indeed, $M_2(\mathbb C)$ has zero Jacobson radical but admits nonzero derivations.

This obstruction has prompted the study of additional conditions ensuring that a derivation on an arbitrary Banach algebra has radical range. 
For the Banach algebra $A$, 
let $Z(A)$ denote its center and $Q(A)$  the set of its quasinilpotent elements. 
For $x,y\in A$, we write $[x,y]=xy-yx$ for their commutator.
In 1992, Mathieu and Runde \cite{MR} proved that if $\delta$ is a derivation on $A$ satisfying $[\delta(x),x]\in Z(A)$ for each $x\in A$, then $\delta$ maps $A$ into its Jacobson radical.
Two years later, Bre\v{s}ar \cite{Bresar94} established the same conclusion for bounded derivations under the assumption that
$[\delta(x),x]\in Q(A)$ for each $x\in A$.
These results highlight the role of commutator conditions in ensuring that a derivation has radical range.

A closely related question is \emph{noncommutative Singer--Wermer conjecture}. 
Let $A$ be a non-commutative Banach algebra and
$\delta$  is a (possibly unbounded)
derivation from  $A$ into itself, does the inclusion $\delta(P)\subseteq P$
hold for each primitive ideal $P\in \operatorname{Prim}(A)$?
The conjecture was established for bounded derivations by Sinclair \cite{S69} in 1969.
For a detailed  discussion of the general problem and its reductions, see Thomas \cite{Thomas09}.

Since the Jacobson radical is the intersection of all primitive ideals, each derivation with radical range necessarily leaves each primitive ideal invariant. 
The converse, however, fails in general. 
It is therefore of interest to determine whether other derivation-like maps also have radical range.
Reverse derivations provide a natural example in this context.

Although derivations and reverse derivations coincide  on commutative algebras, the reverse derivation imposes additional algebraic constraints in the general setting. 
An indication of these constraints can be found in the work of Samman and Alyamani \cite{SA}, who investigated  reverse derivations on prime
and semiprime rings. 
In particular, their results imply that each
reverse derivation on a semiprime complex algebra is a derivation whose range is contained in the center.

In the setting of Banach algebras, attention has also been directed toward the relationship between the ranges of reverse
derivations and the Jacobson radical. In this direction, Hosseini  proved that a reverse derivation on a Banach algebra has radical range if the algebra is semiprime 
\cite[Theorem~2]{Hosseini}. 
He also established this conclusion
for bounded reverse derivations on arbitrary Banach algebras \cite[Corollary~2]{Hosseini}. These results led him to formulate the following two conjectures. 

\begin{conjecture}\label{conj1}
Let $\delta:A\to A$ be a reverse derivation on a complex Banach
algebra $A$. If $[\delta(a),a]\in Z(A)$ for each $a\in A$, then
$\delta(A)\subseteq\operatorname{rad}(A)$.
\end{conjecture}

\begin{conjecture}\label{conj2}
Let $\delta:A\to A$ be a (continuous) reverse derivation on a complex
Banach algebra $A$. If $[\delta(a),a]\in Q(A)$ for each $a\in A$,
then $\delta(A)\subseteq\operatorname{rad}(A)$.
\end{conjecture}

Motivated by these conjectures, we aim to determine whether the centrality and quasinilpotence conditions imposed on the
commutators in the respective conjectures can be dispensed with, that is, whether each reverse derivation on an arbitrary Banach algebra has radical range.
We answer this question affirmatively by proving that each linear reverse derivation $\delta$ on an arbitrary Banach algebra $A$ satisfies
\[
\delta(A)\subseteq\operatorname{rad}(A).
\]
Neither boundedness of \(\delta\) nor semiprimeness of \(A\) is required.
This result  extends the results of Hosseini \cite{Hosseini} and resolves
both conjectures without  any additional conditions on the commutators.

The remainder of this paper is organized as follows.
Section~2 collects the basic definitions and preliminary results needed in the sequel. In Section~3, we establish the main theorem
and derive affirmative answers to the conjectures in \cite{Hosseini} as immediate
corollaries.

\section{Preliminaries}

In this section, we introduce the notation and recall several preliminary facts that will be used in the subsequent proofs. 

Throughout this section, we assume that $A$ is a unital  Banach algebra. All ideals are  two-sided unless otherwise stated. Let $G(A)$ denote the group of invertible elements in $A$.
For $x\in A$, its spectrum and spectral radius are defined by
\[
\sigma_A(x)=\{\lambda\in\mathbb C:
\lambda1-x  \notin G(A)\},
\qquad
r_A(x)=\sup\{|\lambda|:\lambda\in\sigma_A(x)\}.
\]
The spectral radius formula gives
\[
r_A(x)=\lim_{n\to\infty}\|x^n\|^{1/n}.
\]
We denote the set of quasinilpotent elements of $A$ by
\[
Q(A)=\{x\in A:r_A(x)=0\}.
\]
An element $x$ in $A$  is called \emph{nilpotent} if $x^m=0$ for some positive
integer $m$. Every nilpotent element is quasinilpotent, whereas the
converse need not hold.

To describe the radical, let $\operatorname{Prim}(A)$ denote the set
of primitive ideals of $A$. A primitive ideal is the kernel of an
algebraically irreducible representation. Equivalently, it is the
annihilator of a simple left $A$-module. The Jacobson radical of $A$ is
\[
\operatorname{rad}(A)
=\bigcap_{P\in\operatorname{Prim}(A)}P.
\]
The algebra $A$ is called \emph{semisimple} if
$\operatorname{rad}(A)=\{0\}$; is called \emph{prime} if $xAy=\{0\}$ implies $x=0$ or
$y=0$, and \emph{semiprime} if $xAx=\{0\}$ implies $x=0$.
Every primitive algebra is prime and semisimple.
Moreover, primitive ideals of a Banach algebra are closed.
Consequently, for each $P\in\operatorname{Prim}(A)$, the quotient
$A/P$ is a prime semisimple Banach algebra, and in particular
$\operatorname{rad}(A/P)=\{0\}$.
For these standard results, we refer the reader to \cite{Dales}.

The following spectral characterization \cite{Dales}  of the Jacobson  radical will be used
repeatedly:
\begin{align}\label{rad}
x\in\operatorname{rad}(A)
\quad\Longleftrightarrow\quad
r_A(bx)=0\quad\text{for each }b\in A.
\end{align}
In particular, every central quasinilpotent element belongs to
$\operatorname{rad}(A)$. Indeed, if $z\in Z(A)$ and $r_A(z)=0$, then
$(bz)^n=b^nz^n$ for each $b\in A$ and $n\geq1$, so the spectral
radius formula yields
\[
r_A(bz)\leq\|b\|r_A(z)=0.
\]
It follows from \eqref{rad} that $z\in\operatorname{rad}(A)$.
It follows that $Q(A)=\operatorname{rad}(A)$ when $A$ is commutative.
Hence a commutative semisimple complex Banach algebra has no nonzero
quasinilpotent elements.

We next recall  two elementary properties of the spectral radius.
First, if $\varphi\colon A\to B$ is a continuous homomorphism from a Banach algebra $A$
into a  Banach algebra $B$, then the spectral radius formula
yields
\[
r_B(\varphi(x))\leq r_A(x),
\qquad x\in A.
\]
Consequently, $\varphi$ maps quasinilpotent elements of $A$ to
quasinilpotent elements of $B$. In particular, if $L$ is a proper
closed  ideal of $A$ and $q\colon A\to A/L$ denotes the
canonical quotient map, then
\[
r_{A/L}(q(x))=r_{A/L}(x+L)\leq r_A(x),
\qquad x\in A.
\]

Second, the spectral radius is preserved in closed subalgebras. Indeed, if $M$ is
a subalgebra of $A$, then, for every $x\in M$, the spectral
radius formula gives
\[
r_M(x)
=\lim_{n\to\infty}\|x^n\|_M^{1/n}
=\lim_{n\to\infty}\|x^n\|_A^{1/n}
=r_A(x).
\]
Thus, an element of $M$ is quasinilpotent in $M$ if and only if
it is quasinilpotent in $A$. This remains valid when $M$ is
nonunital, in which case the spectral radius is defined via
the unitization of $M$.

Finally, we recall the following identity for the Jacobson
radical of a quotient algebra. If $J$ is a closed two-sided ideal
of $A$ contained in $\operatorname{rad}(A)$, then
\begin{equation}\label{rq}
\operatorname{rad}(A/J)=\operatorname{rad}(A)/J.
\end{equation}
In particular, $x\in\operatorname{rad}(A)$ if and only if $x+J\in\operatorname{rad}(A/J)$ for every $x\in A$.
We refer the reader to \cite{Dales} for more details.

We shall use Thomas's version of the Singer--Wermer theorem
\cite{Thomas}, which requires no bounded assumption.
We state it in the form needed below.

\begin{lemma} \cite{Thomas}\label{TT}
Let $A$ be a commutative Banach algebra. Then every  derivation $\delta:A\to A$
satisfies
\[
\delta(A)\subseteq\operatorname{rad}(A).
\]
\end{lemma}

A direct computation using the definition of the reverse derivation gives the following lemma.
For completeness we give the proof.

\begin{lemma}
Let $A$ be an arbitrary algebra and  $\delta: A\to A$ be a reverse derivation. Then for each $a,b,c,r$, the following identities hold:
\begin{align}
 \delta(a)[b,c]&=[c,a]\delta(b);\label{id1}\\
 \delta(a)[a,b]&=[a,b]\delta(a)=0;\label{id2}\\
 [\delta(b),[a,c]]&=0;\label{id3}\\
 [a,b]r\delta(a)&=0;\label{id4}\\
  [\delta(a),a][b,c]&=0.\label{id5}
\end{align}
\end{lemma}

  \begin{proof}
For each $a,b,c \in A$, 
expanding $\delta((ab)c)=\delta(a(bc))$ gives
\[
 \delta(c)ab+c\delta(b)a+cb\delta(a)
 =\delta(c)ba+c\delta(b)a+bc\delta(a).
\]
Rearranging yields \eqref{id1}.
Setting $c=a$ and $b=a$ separately in \eqref{id1} yields \eqref{id2}.

Replacing $a$ by $a+b$ in $\delta(a)[a,c]=0$ and simplifying, we obtain
\[
\delta(a)[b,c]+\delta(b)[a,c]=0.
\]
Since $\delta(a)[b,c]=-[a,c]\delta(b)$ by \eqref{id1},
it follows that
\[
[\delta(b),[a,c]]=0,
\]
which proves \eqref{id3}.
In addition, replace $b$ by $br$ in $[a,b]\delta(a)=0$ for each $r\in A$.
Since $[a,br]=[a,b]r+b[a,r]$, then \eqref{id2} gives \eqref{id4}.

Finally, by \eqref{id3} and the identity
$[ab,c]=a[b,c]+[a,c]b$, we have
\[
\begin{aligned}
0
&=[\delta(a),[ab,c]]\\
&=[\delta(a),a][b,c]
  +a[\delta(a),[b,c]]
  +[\delta(a),[a,c]]b
  +[a,c][\delta(a),b]\\
&=[\delta(a),a][b,c]+[a,c][\delta(a),b].
\end{aligned}
\]
Moreover, \eqref{id2} and \eqref{id4} give
\[
[a,c][\delta(a),b]
=[a,c]\delta(a)b-[a,c]b\delta(a)=0.
\]
Consequently, $[\delta(a),a][b,c]=0$, thus \eqref{id5} holds.

\end{proof}

\section{Main Theorem}

Now, we give the main theorem of this  section.
 
\begin{theorem}\label{main}
Let $A$ be a  Banach algebra and $\delta:A\to A$ be a  reverse derivation. Then
\[
 \delta(A)\subseteq\operatorname{rad}(A).
\]
\end{theorem}
 
At the beginning of the proof of Theorem \ref{main}, we define
\begin{align*}
 K=\{x\in A:x[a,b]=[a,b]x=0\text{ for each  }a,b\in A\}.
\end{align*}
Then the set $K$ is a closed ideal of 
 $A$.

We first present several lemmas that will be used in the proof of the main theorem.  
\begin{lemma}\label{K3.2}
Let $A$ be a   Banach algebra and $\delta:A\to A$ be a  reverse derivation. Then
\[
 \delta(K)\subseteq K\cap\operatorname{rad}(A).
\]
\end{lemma}
\begin{proof}
Our first step is to prove that $\delta(K)\subseteq K$. For each $a,b\in A$, by the definition of reverse derivations, we have
\begin{align}\label{d1}
 \delta([a,b])=[\delta(b),a]+[b,\delta(a)].
\end{align}
 For each  $x\in K$, applying $\delta$ to
$x[a,b]=[a,b]x=0$ and using \eqref{d1}, we obtain
\begin{align*}
 0&=\delta([a,b])x+[a,b]\delta(x)=[a,b]\delta(x),\\
 0&=\delta(x)[a,b]+x\delta([a,b])=\delta(x)[a,b].
\end{align*}
Hence $\delta(x)\in K$. 

We now proceed to prove that $\delta(K)\subseteq \operatorname{rad}(A)$.  For each $x,y \in K$, define the Jordan product on  $K$ by
$ x\circ y=\frac{xy+yx}{2} $. It is easy to show $(a\circ b)\circ c=a\circ( b\circ c)$ for each $a,b,c \in K$, i.e, the Jordan product $\circ$ satisfies the associate law.
Then $(K,\circ,\|\cdot\|)$ is a commutative Banach algebra.
Moreover, for each $x,y \in K$,  by the definition of reverse derivations, we have
\[
 \delta(x\circ y)=\delta(x)\circ y+x\circ\delta(y).
\]
Therefore,  $\delta|_K$ is a derivation via the Jordan product. Then Lemma \ref{TT} yields
$\delta(K)\subseteq \operatorname{rad}(K,\circ)$.

For each $x\in K$ and set $u=\delta(x)$.
Since $u\in\operatorname{rad}(K,\circ)$, the identities
$u^{\circ n}=u^n$ and the inherited norm give
\[
r_A(u)=r_{(K,\circ)}(u)=0.
\]
For each $b\in A$, the inclusion $u\in K$ implies
$[u,b]u=0$, and induction yields
$(bu)^n=b^nu^n$ for $n\geq1$.
Consequently, the spectral radius formula gives
\[
r_A(bu)\leq\|b\|r_A(u)=0.
\]
By \eqref{rad}, $u\in\operatorname{rad}(A)$.
We conclude that
$\delta(K)\subseteq K\cap\operatorname{rad}(A)$.
This completes the proof.

\end{proof}

\begin{lemma}\label{K3.3}
Let $A$ be a  Banach algebra and $\delta:A\to A$ be a  reverse derivation. For each $a\in A$, 
\begin{align*}
 [\delta(a),a]\in K,\qquad [\delta(a),a]^2=0.
\end{align*}
\end{lemma}
\begin{proof}
For each  $a\in A$, 
denote $t=\delta(a)$ and $h=[t,a]$. By \eqref{id3}, $t$ commutes with
every commutator.
For each $b,c\in A$, expanding $[ab,c]=a[b,c]+[a,c]b$, we obtain
\begin{align}\label{e14}
  0=[t,[ab,c]]=h[b,c]+[a,c][t,b].
\end{align}
Then \eqref{id2} and \eqref{id4} imply
\begin{align}\label{e15}
  [a,c][t,b]=[a,c]tb-[a,c]bt=0-0=0.
\end{align}
Combining  (\ref{e14}) and  (\ref{e15}),
$h[b,c]=0$. 

Since $t$ commutes with
every commutator, 
\[
 [h,[b,c]]=[[t,a],[b,c]]=[t,[a,[b,c]]]-[a,[t,[b,c]]]=0,
\]
It follows that
$[b,c]h=h[b,c]=0$, so $h\in K$. Since $h$ is a commutator,
the definition of $K$ gives $h^2=0$.
\end{proof}

 \begin{lemma}\label{K3.5}
Let $A$ be a unital  Banach algebra and $\delta:A\to A$ be a  reverse derivation. If $\delta(A)\subseteq Q(A)$, then
$\delta(A)\subseteq \operatorname{rad}(A)$. 
\end{lemma}
\begin{proof}
Let $P$ be a primitive ideal of $A$. For each $p\in P$ and $b\in A$, we have $ \delta(pb)=\delta(b)p+b\delta(p)$. Then
\[
 \delta(pb)+P=b\delta(p)+P=(b+P)(\delta(p)+P).
\]
For each $b\in A$, the $\delta(pb)$ is quasinilpotent in $A$, so $(b+P)(\delta(p)+P)$ is quasinilpotent in $A/P$. Since $b+P$ ranges over all of $A/P$, by \eqref{rad}, $\delta(p)+P\in \operatorname{rad}(A/P)$. 
Since $A/P$ is semisimple, we have $\delta(p)+P=0$,
and hence $\delta(p)\in P$.

Let $R=A/P$  and  $s:R\to R$ be the induced reverse derivation on $R$ by
\begin{align*}
s(a+P)=\delta(a)+P, \qquad  a\in A.
\end{align*}
Since $\delta(A)\subseteq Q(A)$, we have $s(R)\subseteq Q(R)$.

Applying  (\ref{id4}) to $s$, we obtain
$
[u,v]r\,s(u)=0$
for each \(u,v,r\in R\).
Thus
\[
[u,v]R\,s(u)=\{0\}.
\]
Since  $R$ is prime, then either 
$u\in Z(R)$ or  $s(u)=0$ for each $u\in R$. 

Suppose, for a contradiction, that $s\ne0$.
Choose $u_0\in R$ such that $s(u_0)\ne0$.
By the preceding argument, $u_0\in Z(R)$.
For each $v\in R$, if $s(v)\ne0$, the same argument
gives $v\in Z(R)$. If $s(v)=0$, then
\[
s(u_0+v)=s(u_0)\ne0.
\]
Hence $u_0+v\in Z(R)$, and we also obtain
$v=(u_0+v)-u_0\in Z(R)$.
Then  $R$ is commutative.
Since $R$ is also semisimple, we have
\[
Q(R)=\operatorname{rad}(R)=\{0\}.
\]
The inclusion $s(R)\subseteq Q(R)$ implies
$s=0$, a contradiction.
Consequently, $s=0$.

By the definition of $s$, we obtain  
$\delta(A)\subseteq P.$
As $P$ was an arbitrary primitive ideal of $A$,
\[
\delta(A)\subseteq
\bigcap_{P\in\operatorname{Prim}(A)}P
=\operatorname{rad}(A).
\]
This completes the proof.
\end{proof}
\begin{lemma}\label{th1}
Let $A$ be a unital Banach algebra and $\delta:A\to A$ be a  reverse derivation. If $[\delta(x),x]=0$ for each $x\in A$, then
$\delta(A)\subseteq\operatorname{rad}(A)$.
\end{lemma}
\begin{proof}
For each $x,y\in A$, replacing $x$ by $x+y$ in $[\delta(x),x]=0$ and expanding, we obtain
\begin{align}\label{e1}
  [\delta(x),y]=[x,\delta(y)].
\end{align}
If \(xy=yx\), comparing the expansions of $\delta(xy)$ and $\delta(yx)$, we also obtain 
\begin{align*}
[\delta(x),y]+[x,\delta(y)]=0.
\end{align*}
Combining with (\ref{e1}), we have 
\begin{align}\label{e2}
[\delta(x),y]=0.
\end{align}
for each $x,y\in A$ with $xy=yx$.

Fix \(x\in A\) and let $M$ be a maximal commutative subalgebra
containing $1$ and $x$.
Then $M$ is closed.
By \eqref{e2},  $\delta(u)$ commutes with $M$ for each $u\in M$.
Maximality leads to $\delta(M)\subseteq M$.  
Hence \(\delta|_M\) is a  derivation on the commutative Banach algebra $M$. Applying Lemma~\ref{TT}, \(\delta(M)\subseteq \operatorname{rad}(M)\). 
Hence $\delta(x)\in\operatorname{rad}(M)$, for fix \(x\in A\). Then we deduce that
$r_A(\delta(x))=r_M(\delta(x))=0$. 
Since $x$ is an arbitrary element in $A$, this yields
\[
\delta(A)\subseteq Q(A).
\]
Applying Lemma~\ref{K3.5}, we conclude that
$\delta(A)\subseteq\operatorname{rad}(A)$.
This completes the proof.

\end{proof}

With these lemmas in place, we now turn to the proof of the main theorem.

\begin{proof}[\textbf{Proof of Theorem \ref{main}}]
We first consider the case where $A$ is unital.  
Define $J=K\cap\operatorname{rad}(A)$. Lemma~\ref{K3.2} gives
$\delta(J)\subseteq J.$
Thus, there is a linear reverse derivation $D$ on $A/J$ by
\[
 D(a+J)=\delta(a)+J, \qquad a\in A
\]
By Lemma~\ref{K3.3},  for each $a\in A$, $h:=[\delta(a),a]\in K$ and $h^2=0$.
Following the same line of argument as in the proof of Lemma \ref{K3.2},    $h\in\operatorname{rad}(A)$, hence $h\in J$.
It follows that
\[
 [D(a+J),a+J]=[\delta(a),a]+J=0.
\]
Lemma~\ref{th1}  and \eqref{rq} now give
\[
 D(A/J)\subseteq\operatorname{rad}(A/J)=\operatorname{rad}(A)/J.
\]
Therefore,  for each $a\in A$,  $\delta(a)+J\in\operatorname{rad}(A)/J$, that is $\delta(a)\in\operatorname{rad}(A)$.

If $A$ is non-unital, form the unitization
$A^1=\mathbb{C}\oplus A$, with
\[
 (\lambda,a)(\mu,b)=(\lambda\mu,ab+\lambda b+\mu a),
 \qquad \|(\lambda,a)\|=|\lambda|+\|a\|,  \qquad a,b\in A,  \lambda,\mu\in \mathbb{C}.
\]
Define $\widetilde\delta(\lambda,a)=(0,\delta(a))$.
Then $\widetilde\delta$ is a reverse derivation on $A^1$.
Applying the unital result and 
$\operatorname{rad}(A^1)\cap A=\operatorname{rad}(A)$, the general case can be established by an analogous argument.
\end{proof}

We are now in a position to give an affirmative answer to the conjectures posed in \cite{Hosseini}. Indeed, the conjectures~\ref{conj1} and~\ref{conj2} in \cite{Hosseini} hold without boundedness.
Moreover, their respective centrality and quasinilpotence hypotheses can both
be omitted. 
 
\begin{corollary} 
Let $\delta:A\to A$ be a reverse derivation on a complex Banach
algebra $A$. If $[\delta(a),a]\in Z(A)$ for each $a\in A$, then
$\delta(A)\subseteq\operatorname{rad}(A)$.

\end{corollary}
\begin{corollary} 
Let $\delta:A\to A$ be a (continuous) reverse derivation on a complex
Banach algebra $A$. If $[\delta(a),a]\in Q(A)$ for each $a\in A$,
then $\delta(A)\subseteq\operatorname{rad}(A)$.
\end{corollary}

In particular, for the semisimple algebra, the following known result holds (see \cite[Corollary 1]{Hosseini}. We recover this result by invoking Theorem  ~\ref{main} in the special case
$\operatorname{rad}(A)={0}.$

\begin{corollary}\cite[Corollary 1]{Hosseini} 
Every linear reverse derivation on a semisimple Banach algebra is zero.
\end{corollary}

\subsection*{AI statement} During the preparation of this manuscript, the authors used GPT 6 Sol for searching
necessary references, examining mathematical arguments, and language editing. The authors takes full
responsibility for the final version.

\end{document}